\documentclass[11pt,reqno]{amsart}
\usepackage[a4paper,margin=30mm]{geometry}
\usepackage{amsmath,amssymb,mathtools}
\usepackage{microtype,booktabs}
\usepackage[colorlinks=true,linkcolor=blue,citecolor=blue,urlcolor=blue]{hyperref}
\hypersetup{
  bookmarksdepth=1,
  pdfsubject={Deformation classification of irreducible holomorphic symplectic fourfolds},
  pdfkeywords={Hyperkahler manifolds, Betti numbers, Lagrangian fibrations, parabolic cohomology, Fujiki constants}
}

\newtheorem{theorem}{Theorem}[section]
\newtheorem{proposition}[theorem]{Proposition}
\newtheorem{lemma}[theorem]{Lemma}

\theoremstyle{definition}

\theoremstyle{remark}

\numberwithin{equation}{section}

\newcommand{\R}{\mathbb{R}}
\newcommand{\C}{\mathbb{C}}
\newcommand{\Q}{\mathbb{Q}}
\newcommand{\Z}{\mathbb{Z}}
\newcommand{\F}{\mathbb{F}}
\newcommand{\PP}{\mathbb{P}}
\DeclareMathOperator{\td}{td}
\DeclareMathOperator{\rk}{rk}
\DeclareMathOperator{\len}{length}
\DeclareMathOperator{\divis}{div}
\DeclareMathOperator{\Pic}{Pic}

\title{Hyperk\"ahler Fourfolds with $b_2=23$ Are of $K3^{[2]}$ Type}
\author{Jie Fu}
\address{Jie Fu, Qiuzhen College, Tsinghua University, Beijing, China}
\email{fu-j21@mails.tsinghua.edu.cn}
\author{Shihao Wang}
\address{Shihao Wang, Qiuzhen College, Tsinghua University, Beijing, China}
\email{wangshihao25@mails.tsinghua.edu.cn}
\author{Zhiwei Zheng}
\address{Zhiwei Zheng, Yau Mathematical Sciences Center, Tsinghua University, Beijing, China}
\email{zhengzhiwei@mail.tsinghua.edu.cn}
\date{}

\begin{document}

\begin{abstract}
We prove that a smooth compact irreducible hyperk\"ahler manifold of dimension four with $b_2=23$ must be of $K3^{[2]}$ type. 
\end{abstract}

\maketitle

\tableofcontents

\section{Introduction}\label{sec:introduction}

A compact K\"ahler manifold $X$ is called a \emph{smooth compact irreducible hyperk\"ahler manifold} (or IHS manifold for short) if it is simply connected and $H^0(X,\Omega_X^2)$ is spanned by an everywhere nondegenerate holomorphic two-form. We write $b_j(X)=\dim_{\Q}H^j(X,\Q)$. In complex dimension two, every IHS manifold is a K3 surface and has $b_2=22$.

In each complex dimension $2n\ge4$, Beauville~\cite{Beauville83} constructed two deformation types of IHS manifolds: the Hilbert scheme $S^{[n]}$ of $n$ points on a K3 surface $S$, with $b_2=23$, and the generalized Kummer variety $\mathrm{Kum}_n$, with $b_2=7$. O'Grady's examples in dimensions six and ten have $b_2=8$ and $24$, respectively. In dimension four, the Hilbert square and the generalized Kummer fourfold are the only known deformation types. 

For an IHS fourfold $X$, Guan~\cite[Main Theorem]{Guan} proved that
\begin{equation*}
  3 \le b_2(X) \le 23,
\end{equation*}
with $b_2(X) \in \{3,4,5,6,7,8,23\}$, and that the extremal case $b_2(X) = 23$ forces $(b_3(X), b_4(X)) = (0, 276)$. Consequently, any IHS fourfold with $b_2(X) = 23$ has the complete Betti vector of $S^{[2]}$, namely
\begin{equation*}
  (b_0, \ldots, b_8) = (1, 0, 23, 0, 276, 0, 23, 0, 1).
\end{equation*}
Beauville~\cite[Question~4]{Beauville} asked whether the condition $b_2(X) = 23$ suffices to uniquely determine the deformation type of $X$.


Debarre, Huybrechts, Macr\`i, and Voisin~\cite[Theorem~1.5]{DHMV} proved that an IHS fourfold $X$ is of $\mathrm{K3}^{[2]}$ deformation type if it admits integral cohomology classes $\ell, x \in H^2(X,\Z)$ satisfying
\begin{equation}\label{eq:intro-DHMV}
  \int_X \ell^4 = 0 \qquad \text{and} \qquad \int_X \ell^2 x^2 = 2.
\end{equation}

In this paper, we show that

\begin{theorem}\label{thm:main}
Let $X$ be an IHS fourfold with $b_2(X) = 23$. Then $X$ is deformation equivalent to the Hilbert square $S^{[2]}$ of a K3 surface $S$.
\end{theorem}

To apply~\eqref{eq:intro-DHMV}, it suffices to prove the Fujiki constant $c_X$ equals $1$ and to find a primitive isotropic class $\ell$ of divisibility one. We choose $\ell$ with divisibility bounded by the fifth Smith invariant factor of $q_0$. On a projective deformation of $X$, we realize $\ell$ as the hyperplane pullback of a Lagrangian fibration $f\colon X'\to\PP^2$ using~\cite{HuybrechtsXu,EFGMS,EngelMauri,KOS}.

Let $\kappa=\sum_i\rk(T_i-I)$, where $T_i$ is the local monodromy on the first homology of a smooth fiber around the $i$-th singular value on a general line $L$. We prove
\[
  29\le\kappa\le30.
\]
For the lower bound, the rank-$21$ lattice $\ell^\perp/\Z\ell$ embeds primitively into the integral parabolic cohomology lattice $P$ on $L$, whose rank is $\kappa-8$. For the upper bound, we pass to principally polarized quotients of the smooth fibers and compute the contributions of the singular fibers to the Hodge degree and to the vanishing of $\chi_{10}$ along the period curve.

Thus $\ell^\perp/\Z\ell$ has corank at most one in $P$. Its induced pairing gives a lower bound for $|\det P|$ in terms of the Smith factors of $q_0$. The local monodromies give an upper bound. Comparing the two bounds forces $c_X=\divis_{q_0}(\ell)=1$.

\medskip
\noindent\textbf{Structure of the paper.}
Section~\ref{sec:models} constructs the fibration and describes its singular fibers. Sections~\ref{sec:conductor} and~\ref{sec:parabolic} study the ramification and parabolic cohomology on a general line. Section~\ref{sec:classification} proves Theorem~\ref{thm:main}.

\medskip
\noindent\textbf{Acknowledgements.}
We thank Bin Wang and Chenglong Yu for related discussions. 

\medskip

\noindent\textbf{Note.}
We noticed the recent result in~\cite{Baji} claiming IHS fourfolds with $b_2\ge 5$ must be of $K3^{[2]}$ or generalized Kummer type. The present paper is worked out independently.

\medskip
\noindent\textbf{Use of AI tools.}
We developed the main arguments of this paper over multiple rounds of discussion with GPT-6 Astra and GPT-6.2 Astra. We independently checked and finalized the entire manuscript and take full responsibility for its contents.

\section{Characteristic Numbers and Lagrangian Models}\label{sec:models}

\subsection{Chern numbers and the Fujiki constant}

Let $X$ be an IHS fourfold with $b_2(X) = 23$. Let $q_0$ denote the primitive integral Beauville--Bogomolov--Fujiki bilinear form on $H^2(X,\Z)$, and let $c_X \in \Q_{>0}$ be the normalized Fujiki constant by
\begin{equation}\label{eq:intro-fujiki}
  \int_X u^4 = 3c_X q_0(u,u)^2, \qquad u\in H^2(X,\Z).
\end{equation}
Polarizing~\eqref{eq:intro-fujiki} gives
\begin{equation}\label{eq:polarized-fujiki}
  \int_X u_1 u_2 u_3 u_4 = c_X \bigl( q_0(u_1,u_2)q_0(u_3,u_4) + q_0(u_1,u_3)q_0(u_2,u_4) + q_0(u_1,u_4)q_0(u_2,u_3) \bigr)
\end{equation}
for all $u_1,u_2,u_3,u_4 \in H^2(X,\Z)$. For a primitive class $\ell \in H^2(X,\Z)$, we write $\divis_{q_0}(\ell)$ for the positive generator of the ideal $q_0(\ell, H^2(X,\Z)) \subset \Z$. Both $q_0$ and $c_X$ are invariant under smooth deformations and parallel transport.

\begin{lemma}\label{lem:chern-fujiki}
Let $X$ be an IHS fourfold with $b_2(X) = 23$. Then
\begin{enumerate}
  \item[\textup{(i)}] $b_3(X) = 0$, $b_4(X) = 276$, and
  \begin{equation}\label{eq:fourfold-cherns}
    \int_X c_4(X) = 324, \qquad \int_X c_2(X)^2 = 828, \qquad \int_X \sqrt{\td_X} = \frac{25}{32}.
  \end{equation}
  \item[\textup{(ii)}] $t := \sqrt{c_X}$ is a positive integer, and for all $x, y \in H^2(X,\Z)$ we have
  \begin{equation}\label{eq:c2-linear}
    \int_X c_2(X) x y = 30 t \, q_0(x,y).
  \end{equation}
\end{enumerate}
\end{lemma}
\begin{proof}
\textup{(i)} For $b_2(X) = 23$, Guan~\cite[Main Theorem]{Guan} proved that $b_3(X) = 0$ and $b_4(X) = 276$. By Poincar\'e duality and simple connectedness, $\int_X c_4(X) = \chi_{\mathrm{top}}(X) = 2 + 2(23) + 276 = 324$. Since $\chi(X, \mathcal{O}_X) = 3$, Hirzebruch--Riemann--Roch gives
\[
  3 = \frac{1}{720} \int_X \bigl(3c_2(X)^2 - c_4(X)\bigr),
\]
whence $\int_X c_2(X)^2 = 828$. Expanding the degree-eight component of the square root of the Todd class then yields
\[
  \int_X \sqrt{\td_X} = \frac{1}{5760} \int_X \bigl(7c_2(X)^2 - 4c_4(X)\bigr) = \frac{7 \cdot 828 - 4 \cdot 324}{5760} = \frac{25}{32}.
\]

\textup{(ii)} By the generalized Fujiki relation for $c_2(X)$ (see~\cite[Theorem~1.22]{Ehrhard}), the quadratic form $h\mapsto\int_X c_2(X)h^2$ is proportional to $q_0(h,h)$ on $H^2(X,\R)$. For any K\"ahler class $h$, the fourfold Hitchin--Sawon identity~\cite{HitchinSawon} (see also~\cite[Lemma~2]{Sawon} and~\cite[(14)]{DHMV}) gives
\[
  \left(\int_X c_2(X) h^2\right)^2 = 384 \left(\int_X \sqrt{\td_X}\right) \int_X h^4 = 900 c_X q_0(h,h)^2.
\]
Since $\int_X c_2(X) h^2$ and $q_0(h,h)$ are positive on the K\"ahler cone, taking the positive square root determines the proportionality constant, and polarization gives~\eqref{eq:c2-linear} with $t = \sqrt{c_X} > 0$.

We recall the argument of Kapustka~\cite[Proposition~2.1]{Kapustka} showing that $t \in \Z_{>0}$. The pairing $(x,y) \mapsto \int_X c_2(X)xy$ is integral and $q_0$ is primitive, so $30t \in \Z$ and $t \in \Q_{>0}$. At any odd prime $p$, primitivity and polarization provide a class $u \in H^2(X,\Z)$ with $p \nmid q_0(u,u)$, so $\int_X u^4 = 3c_X q_0(u,u)^2 \in \Z$ implies $v_p(c_X) \ge -v_p(3) \ge -1$. The same argument gives $v_2(c_X) \ge 0$ if there is an integral class of odd norm. Then
\[
  q_0(u,u)q_0(v,v)+2q_0(u,v)^2\equiv 2\pmod 4.
\]
By the polarized Fujiki formula,
\[
  \int_X u^2v^2
  =c_X\bigl(q_0(u,u)q_0(v,v)+2q_0(u,v)^2\bigr)
  \in\Z.
\]
Hence $0\le v_2\!\left(\int_X u^2v^2\right)
=v_2(c_X)+1$, so $v_2(c_X)\ge -1$. Since $c_X = t^2$ with $t \in \Q_{>0}$, every valuation $v_p(c_X) = 2v_p(t)$ is even, hence nonnegative. Thus $t \in \Z_{>0}$.
\end{proof}

\subsection{The Lagrangian fibration and its singular fibers}

\begin{lemma}\label{lem:model}
Given a primitive isotropic class $\ell \in H^2(X,\Z)$ of $q_0$, there is a projective deformation of $X$ carrying a Lagrangian fibration $f \colon X \to \PP^2$ whose hyperplane pullback is the prescribed class, up to sign and parallel transport. We may choose the deformation very generally in a locus of Picard number two. The general fiber over each discriminant component is reduced of type $\mathrm{I}$, $\mathrm{II}$, $\mathrm{III}$, or $\mathrm{IV}$.
\end{lemma}

\begin{proof}
Apply the proof of \cite[Proposition~2.1]{FWZ} with $\eta=\ell$. This gives a very general projective model of Picard number two with a Lagrangian fibration whose base is $\PP^2$ by
Huybrechts--Xu~\cite{HuybrechtsXu}. After parallel transport, $f^*c_1(\mathcal O_{\PP^2}(1))\in\Q\ell$. The pullback is primitive in $\Pic(X)$ by \cite[Remark~3.5]{KOS}, hence in $H^2(X,\Z)$ by the Lefschetz $(1,1)$ theorem. Since $\ell$ is primitive, the pullback equals $\pm\ell$. The assertion on singular fibers follows
from \cite[Corollary~1.2]{KOS}.
\end{proof}

Replacing $X$ by the very general projective model of Lemma~\ref{lem:model}, we work outside finitely many points of $\PP^2$ so that the discriminant components are smooth and disjoint and Kim's local models~\cite{Kim} apply. For a smooth fiber $F$, put $\Lambda = H_1(F,\Z)$ and let $E \in H^2(F,\Z)$ be the primitive positive polarization generating the saturation of the restriction of $H^2(X,\Z)$.

To see that the image of $H^2(X,\Z) \to H^2(F,\Z)$ has rank one with kernel $\ell^\perp$, observe that all restrictions to the Lagrangian fiber $F$ have type $(1,1)$. Since $[F] = \ell^2$, for any $z \in \ell^\perp$ and any ample class $h$, equation~\eqref{eq:polarized-fujiki} gives $\int_F (z|_F)^2 = \int_X \ell^2 z^2 = 0$ and $\int_F (z|_F)(h|_F) = \int_X \ell^2 z h = 0$. The Hodge index theorem on $F$ implies $z|_F = 0$. Conversely, pairing with $h|_F$ detects any class outside $\ell^\perp$.

The positive primitive polarization $E$ on $\Lambda \simeq \Z^4$ has elementary divisors $(1,D)$ for a positive integer $D$, and its polarization kernel is $K(E) \simeq (\Z/D\Z)^2$. Write $d = \divis_{q_0}(\ell)$. If $x \in H^2(X,\Z)$ satisfies $q_0(\ell,x) = d$, then after adjusting signs we have $x|_F = mE$ for an integer $m > 0$. Since $[F] = \ell^2$, the polarized Fujiki formula gives $\int_F (x|_F)^2 = \int_X \ell^2 x^2 = 2c_X d^2$, whereas $E$ of type $(1,D)$ satisfies $\int_F (mE)^2 = 2m^2 D$. Hence
\begin{equation}\label{eq:relative}
  D = c_X (d/m)^2.
\end{equation}

Fix a general line $L \subset \PP^2$ meeting the discriminant divisor $\Delta$ transversely in its smooth locus. Write $L\cap\Delta=\{p_1,\ldots,p_N\}$. Every local sum below runs over these points. Let $T_i$ be the local monodromy of a meridian at $p_i$ and write $r_i = \rk(T_i - 1)$. We record the local structure of the two kinds of singular fibers along $L$.

\begin{lemma}\label{lem:type-I}
For a Type $\mathrm{I}_k$ fiber $X_0$,
\begin{enumerate}
\item There is a primitive $v\in\Lambda$ such that, with
$\delta=\divis_E(v)$,
\begin{equation}\label{eq:wheel-monodromy}
  T=1\pm k v\frac{E(v,-)}{\delta},
  \qquad r_i=1.
\end{equation}
\item One has $\delta\mid D$. Each irreducible component $B_j$ of the singular locus of $X_0$ is an elliptic curve, and the induced polarization on $B_j$ has degree
$D/\delta$.
\end{enumerate}
\end{lemma}

\begin{proof}

By Kim's classification~\cite[Theorem~5.1.1]{Kim}, $X_0$ consists of $k$ degree-zero $\PP^1$-bundles over an elliptic curve $B$, with successive infinity and zero sections identified by translations. Their topological triviality gives a choice of basis
\[
  H_1(F,\Z)=\Z e_1\oplus\Z e_2\oplus\Z v\oplus\Z u,
\]
where $e_1,e_2$ lift a basis of $H_1(B,\Z)$, $v$ is the vanishing circle, and $u$ passes through the $k$ successive identifications once. Define
\[
  \varphi(u)=1,\qquad
  \varphi(v)=\varphi(e_1)=\varphi(e_2)=0.
\]
Each of the $k$ double loci contributes the same operator
$\pm v\varphi$ in the nodal Picard--Lefschetz formula
\cite[Proposition~5.13]{EFS}. Thus
\[
  T-1=\pm kv\varphi,\qquad \rk(T-1)=1.
\]
Since $E(Tu,Ty)=E(u,y)$,
\[
  E(v,y)=E(v,u)\varphi(y),\qquad
  |E(v,u)|=\delta.
\]
This proves~\eqref{eq:wheel-monodromy}.

The elliptic component has homology $\ker E(v,-)/\Z v$, with its induced polarization. Choosing a basis of this quotient and lifting it to $\Lambda$, we obtain, after adjusting signs,
\[
  [E]=
  \begin{pmatrix}
    0&\delta&0&0\\
    -\delta&0&\alpha&\beta\\
    0&-\alpha&0&b\\
    0&-\beta&-b&0
  \end{pmatrix},
  \qquad
  D=|\operatorname{Pf}(E)|=\delta|b|.
\]
Its polarization degree is therefore $|b|=D/\delta$.
\end{proof}

\begin{lemma}\label{lem:types-II-III-IV}
For Types $\mathrm{II}$, $\mathrm{III}$, and $\mathrm{IV}$, respectively,
\begin{enumerate}
\item The Euler weight and monodromy order are
\[
  (\mu,r_0)=(2,6),(3,4),(4,3),\qquad r_i=2.
\]
\item The polarization degree $a$ on the moving elliptic
factor of the product good-reduction cover satisfies
$a\mid D$.
\item The singular elliptic curve has polarization degree
$D/a$.
\end{enumerate}
\end{lemma}

\begin{proof}
Kim's classification
\cite[Theorem~5.2.1 and Propositions~6.2.1--6.2.2]{Kim}
gives
\[
  X_0=(C\times B)/G,\qquad
  Y_0=(A\times B)/G.
\]
Here $C$ is the singular Kodaira curve, $Y_0$ is the good-reduction fiber, and $A,B$ are smooth elliptic curves. The inertia generator acts on $A\times B$ as $(\zeta,1)$, with $\operatorname{ord}(\zeta)=r_0$, and
\[
  G\hookrightarrow A^\zeta,\qquad G\hookrightarrow B,
  \qquad
  A^\zeta=\ker(\zeta-1),\qquad |A^\zeta|=\mu-1.
\]
Thus $G$ is cyclic, and
\[
  T_{\Q}\simeq\zeta_*\oplus1,\qquad \rk(T-1)=2.
\]

Let $\widetilde E$ be the pulled-back polarization. For $x\in H_1(A,\Q)$ and $y\in H_1(B,\Q)$,
\[
  \widetilde E((\zeta_*-1)x,y)=0.
\]
Since $\zeta_*-1$ is invertible, the mixed pairings vanish. Writing $a,b$ for the two elliptic polarization degrees and $g=|G|$, we obtain
\[
  \widetilde E=E_A\oplus E_B,\qquad ab=gD.
\]

The polarization kernel upstairs and its quotient are
\[
  K'=A[a]\oplus B[b],\qquad K(E)=G^\perp/G,
\]
where orthogonality is taken for the polarization pairing. Because $G\hookrightarrow B[b]$, perfectness of this pairing gives
\[
  B[b]\twoheadrightarrow\operatorname{Hom}(G,\C^\times).
\]
Hence every pairing character arising from $A[a]$ can be cancelled on $B[b]$, so
\[
  G^\perp\twoheadrightarrow A[a],\qquad
  K(E)\twoheadrightarrow A[a]/\operatorname{pr}_A(G).
\]
The subgroup $\operatorname{pr}_A(G)$ is cyclic; therefore,
for some $c\mid a$,
\[
  A[a]/\operatorname{pr}_A(G)
  \simeq\Z/c\Z\oplus\Z/a\Z.
\]
Taking exponents gives $a\mid D$.

Finally, the identity component $\{0_A\}\times B$ of the inertia-fixed locus in $A\times B$ in good reduction identifies with the curve $\{q\}\times B$, where $q$ is a smooth point of $C$, of the covered singular fiber via the relative translation group \cite[Proposition~4.2.4 and Theorem~6.1.4]{Kim}. Transport of its fundamental class gives degree $b$ on a smooth slice $\{q\}\times B$. If $p$ is the unique singular point of $C$, then
\[
  [\{p\}\times B]=[\{q\}\times B]
  \quad\text{in }H_2(C\times B,\Z).
\]
The singular locus of $X_0$ is $B/G$. Since the quotient map $B\to B/G$ has degree $g$, we have
\[
  \deg(E|_{B/G})=\frac bg=\frac Da.
\]
\end{proof}

\begin{table}[htbp]
\centering
\renewcommand{\arraystretch}{1.3}
\begin{tabular*}{\textwidth}{@{\extracolsep{\fill}}ccccccc@{}}
\toprule
Type & $r_i$ & $r_0$ & Euler weight & Torus degree & $w_i$ & $1-\mathrm{lct}_i$ \\
\midrule
$\mathrm{I}_k$ & $1$ & $1$ & $k$ & $D/\delta_i$ & $k/\delta_i$ & $0$ \\
$\mathrm{II}$  & $2$ & $6$ & $\mu=2$ & $D/a_i$ & $2/a_i$ & $2/12$ \\
$\mathrm{III}$ & $2$ & $4$ & $\mu=3$ & $D/a_i$ & $3/a_i$ & $3/12$ \\
$\mathrm{IV}$  & $2$ & $3$ & $\mu=4$ & $D/a_i$ & $4/a_i$ & $4/12$ \\
\bottomrule
\end{tabular*}
\caption{Local invariants of the transverse singular fibers along $L$.}
\label{tab:localfibers}
\end{table}

Define the ramification $\kappa$ and the normalized weight $W_D$ by
\begin{equation}\label{eq:Cf-WD}
  \kappa = \sum_i r_i, \qquad W_D = \sum_i w_i,
\end{equation}
where $w_i = k_i/\delta_i$ on wheels and $w_i = \mu_i/a_i$ on additive fibers, as summarized in Table~\ref{tab:localfibers}.

\begin{proposition}\label{prop:weighted-discriminant}
Along the general line $L \subset \PP^2$, we have
\begin{equation}\label{eq:weighted}
  D W_D^2 = 900, \qquad s \coloneqq \sqrt{D} = \frac{td}{m} \in \Z_{>0}.
\end{equation}
\end{proposition}
\begin{proof}
Rescale an ample class by a positive rational number so that the resulting rational K\"ahler class $h'$ restricts to $E$ on $F$. the polarization degrees on the elliptic curves in the
singular loci are $D/\delta_i$ and $D/a_i$ with Euler weights $k_i$ and $\mu_i$, respectively, as in Table~\ref{tab:localfibers}. Ehrhard's weighted discriminant formula~\cite[Theorem~2.14]{Ehrhard} (compare~\cite[Theorems~6 and~8]{Sawon} for good singular fibers) gives
\[
  \int_X c_2(X) \ell h' = D W_D.
\]
Since $(h' - x/m)|_F = 0$, we have $q_0(\ell, h') = q_0(\ell, x/m) = d/m$. By~\eqref{eq:c2-linear}, $D W_D = 30 t d / m$. Combining this with $D = t^2(d/m)^2$ from~\eqref{eq:relative} gives $D W_D^2 = 900$ and $s = \sqrt{D} = td/m$. Since $D \in \Z_{>0}$ and $\sqrt{D} \in \Q_{>0}$, it follows that $s \in \Z_{>0}$.
\end{proof}

\section{The Upper Bound for the Ramification}\label{sec:conductor}

\begin{lemma}\label{lem:monodromy-connected}
In the setting of Lemma~\ref{lem:model}, the period map of $f$
is generically finite onto its image, and a very general smooth
fiber of $f$ is simple.
\end{lemma}
\begin{proof}
For the chosen model in Lemma~\ref{lem:model}, $\dim_{\Q}T(X)_{\Q}=23-2=21$ and
$\operatorname{End}_{\mathrm{HS}}(T(X)_{\Q})=\Q$. Hence $f$ is non-isotrivial by Kim--Laza--Martin~\cite[Lemma~6.3]{KLM}. By Bakker's theorem~\cite[Theorem~1]{Bakker}, the period map of $f$ is generically finite onto its image.

Choose a very general line $L$ and a very general point
$b\in L^\circ=L\cap U$. By Varvak~\cite[Corollary~4.5]{VarvakMon}, the monodromy representation of $\pi_1(U,b)$ on $H_1(F_b,\Q)$ is absolutely irreducible. Suppose that $F_b$ is not simple. By~\cite[Corollary~1.3 and the beginning of \S5]{VarvakMT}, $F_b$ is isogenous to a product of two non-isogenous elliptic curves, and monodromy permutes the corresponding summands $V_1,V_2$ of $H_1(F_b,\Q)$.

An operator exchanging $V_1$ and $V_2$ has zero diagonal blocks and hence trace zero. Since the local monodromy traces in Types~$\mathrm I$--$\mathrm{IV}$ are $4,3,2,1$, respectively, the monodromy around each puncture of $L$ preserves both summands. These loops generate $\pi_1(L^\circ,b)$, and the inclusion induces a surjection $\pi_1(L^\circ,b)\twoheadrightarrow\pi_1(U,b)$
\cite{Chen}. Thus $V_1$ is invariant under the full monodromy group, a contradiction to irreducibility.
\end{proof}

In this section, we will prove the following upper bound of $\kappa$.

\begin{proposition}\label{prop:upper}
For the Lagrangian fibration chosen in Lemma~\ref{lem:model} and a general line $L\subset\PP^2$, we have
\begin{equation}\label{eq:conductor-bound}
  \kappa=\sum_{p_i\in L\cap\Delta}\rk(T_i-I)\le 30.
\end{equation}
\end{proposition}

When the general fiber is principally polarized (for $D=1$) and indecomposable and all punctures are of Type~$\mathrm I$, Thier's bound $\deg\Delta\le 30$~\cite[Corollary~3.25]{Thier} already gives $\kappa\le 30$. Indeed, $L$ meets $\Delta$ transversely, and each puncture contributes $\rk(T_i-I)=1$, so
\[
  \kappa=\#(L\cap\Delta)=\deg(\Delta_{\mathrm{red}})\le 30.
\]

For $D>1$, the principally polarized quotient family is defined over a finite cover of $L\cap U$, so Thier's corollary does not apply directly. We use the normalized vanishing orders of $\chi_{10}$ on the cover to bound $\kappa$ on $L$, including the contributions from fibers of Types~$\mathrm{II}$--$\mathrm{IV}$. Since $\operatorname{div}(\chi_{10})=\partial+2\overline{\mathcal A}_{1,1}$~\cite[Section~6]{Clery}, we compute the intersection of the period curve with the toroidal boundary $\partial$ of $\mathcal A_2$ and estimate its intersection with the closure $\overline{\mathcal A}_{1,1}$ of the elliptic product locus.

Let $A\to L^\circ$ be the family with fibers $A_b=\operatorname{Alb}(F_b)$, and let $\lambda_E:A\to A^\vee$ be its polarization of type $(1,D)$.
Let $C^\circ\to L^\circ$ be the finite \'etale cover whose fiber over $b$ consists of all the cyclic subgroups $H\subset\ker(\lambda_{E,b})$ of order $D$.

\begin{lemma}\label{lem:cyclic-principal-quotient}
The quotients $A_b/H$ form a principally polarized family over
$C^\circ$. Its general fiber is indecomposable on each connected
component.
\end{lemma}

\begin{proof}
Let $\mathcal H\subset A_{C^\circ}$ be the subgroup whose fiber at $(b,H)$ is $H$. Since $H$ is cyclic, the alternating pairing on $\ker(\lambda_{E,b})$ is trivial on $H\times H$. Thus the quotient isogeny $\rho_H:A_{C^\circ}\to A_{C^\circ}/\mathcal H$
admits a polarization $\lambda'$ satisfying
\[
  \rho_H^\vee\lambda'\rho_H=\lambda_E,\qquad
  \deg\lambda'=\frac{\deg\lambda_E}{(\deg\rho_H)^2}
              =\frac{D^2}{D^2}=1.
\]
Since the quotient isogeny induces an isomorphism on local systems of the rational first homology, Lemma~\ref{lem:monodromy-connected}
implies that the general principally polarized quotient is indecomposable on each component of $C^\circ$.
\end{proof}

To avoid orbifold points when computing the intersection of the period curve with the boundary divisor $\partial$ of $\overline{\mathcal A}_2$, we pass to a further finite cover of $C^\circ$ on which the quotient family has full level $M$ structure, with $M\ge3$. After semistable reduction, let $\pi:\widetilde L\to L$ be the resulting finite map of smooth projective curves and put $n=\deg\pi$. The extended period map and the map forgetting the level structure are
\[
  \widetilde L
  \xrightarrow{\ \widetilde\varphi\ }
  \overline{\mathcal A}_2(M)
  \xrightarrow{\ \rho\ }
  \overline{\mathcal A}_2,
  \qquad \varphi=\rho\circ\widetilde\varphi,
\]
where $\overline{\mathcal A}_2(M)$ denotes the toroidal compactification with full level $M$ structure. Write $\lambda$ for the Hodge line bundle on $\overline{\mathcal A}_2$. We call $h=\frac{1}{n}\deg(\varphi^*\lambda)$ the normalized Hodge degree of the quotient family.

\begin{lemma}\label{lem:quotient-hodge-degree}
\begin{equation}\label{eq:hodge-degree}
  h=3-\sum_{p_i\text{of Types }\mathrm{II}\text{--}\mathrm{IV}}\frac{\mu_i}{12}.
\end{equation}
\end{lemma}

\begin{proof}

For the original family, \cite[Lemma~4.1]{FWZ} with $n=2$ gives the normalized Hodge degree
\[
  3-\frac{N_{\mathrm{II}}}{6}-\frac{N_{\mathrm{III}}}{4}
   -\frac{N_{\mathrm{IV}}}{3}
  =3-\sum_{p_i\text{of Types }\mathrm{II}\text{--}\mathrm{IV}}
       \frac{\mu_i}{12},
\]
where $N_{\mathrm{II}},N_{\mathrm{III}},N_{\mathrm{IV}}$ count
the points of the respective types. 
\end{proof}

Let
\[
  \Delta_\varphi=\frac{1}{n}\pi_*(\varphi^*\partial)
\]
be the normalized pullback of the boundary divisor on $L$.
Here we take the further cover of the same degree on each
component of $C^\circ$.

\begin{lemma}\label{lem:type-i-boundary}
At a puncture $p_i$ of Type~$\mathrm I_{k_i}$, we have
$\operatorname{mult}_{p_i}(\Delta_\varphi)=k_i$.
At a puncture of Type~$\mathrm{II}$, $\mathrm{III}$, or
$\mathrm{IV}$, this multiplicity is zero.
\end{lemma}

\begin{proof}
In Types~$\mathrm{II}$--$\mathrm{IV}$, the quotient family has good reduction after finite base change. Thus $\varphi$ maps every point above $p_i$ into $\mathcal A_2$, and the boundary
multiplicity is zero.

Suppose that $p_i$ has Type~$\mathrm I_{k_i}$. Let $v$ be the primitive vanishing cycle and put $\delta=\divis_E(v)$.
For each cyclic subgroup $H$, write $v_H=v/s_H$ for the
primitive generator of $\Q v\cap\Lambda_H$, where $\Lambda_H$
is the homology lattice of the quotient. At a point $z$ above
$p_i$ with ramification index $e_z$, the local monodromy is
\[
  T^{e_z}(w)-w
  =\pm e_z k_i\frac{s_H^2}{\delta}\,E(v_H,w)v_H.
\]
Let $\partial_M$ be the reduced boundary at level $M$ and put
$d_z=\operatorname{mult}_z(\widetilde\varphi^*\partial_M)$. Comparing coefficients and using $\rho^*\partial=M\partial_M$, we obtain
\[
  \operatorname{mult}_{z}(\varphi^*\partial)
  = M d_z
  = e_z k_i\frac{s_H^2}{\delta}.
\]

A loop around $p_{i}$ sends $H$ to $T_iH$. Thus the point above $p_{i}$ corresponding to the orbit of $H$ has ramification index equal
to the orbit size $\min\{r\ge1:T_i^rH=H\}$. Let $\mathcal H_b$ be the set of cyclic subgroups of order $D$ in $\ker(\lambda_{E,b})$. Summing over the orbits and dividing by the cover degree therefore gives
\[
  \operatorname{mult}_{p_i}(\Delta_\varphi)
  =\frac{1}{|\mathcal H_b|}
    \sum_{\mathcal O}\sum_{H\in\mathcal O}
    \frac{k_i s_H^2}{\delta}
  =\frac{k_i}{\delta\,|\mathcal H_b|}
    \sum_{H\in\mathcal H_b}s_H^2.
\]
It remains to compute the average of $s_H^2$. Fix a prime $p\mid\delta$ and write $a=v_p(D)$. For $1\le j\le v_p(\delta)$, the class $z=v/p^j+\Lambda$ has order $p^j$ because $v$ is primitive. Since $\Lambda_H/\Lambda=H$, we have $p^j\mid s_H$ if and only if $z\in H$.

Write $H_p$ for the $p$-primary part of $H$. It is cyclic of
order $p^a$ in $(\Z/p^a\Z)^2$, and $z\in H$ exactly when $z\in H_p$. Choose coordinates with $z=(p^{a-j},0)$. If $(x,y)$ generates $H_p$, then $p^{a-j}(x,y)$ generates its unique subgroup of order $p^j$. Thus $z\in H_p$ exactly when $p\nmid x$ and $p^j\mid y$. Each $H_p$ has the same number of generators and the same number of choices for the other primary parts of $H$. Counting generators gives
\[
  \frac{\#\{H\in\mathcal H_b:p^j\mid s_H\}}{|\mathcal H_b|}
  =\frac{(p^a-p^{a-1})p^{a-j}}{p^{2a}-p^{2a-2}}
  =\frac{1}{p^{j-1}(p+1)}.
\]

For each $H$, write $p^{2v_p(s_H)}=1+\sum_{j=1}^{v_p(s_H)}(p^{2j}-p^{2j-2})$. The $j$-th summand occurs exactly when $p^j\mid s_H$. Hence
\[
  \frac{1}{|\mathcal H_b|}
  \sum_{H\in\mathcal H_b}p^{2v_p(s_H)}
  =1+\sum_{j=1}^{v_p(\delta)}
      \frac{p^{2j}-p^{2j-2}}{p^{j-1}(p+1)}
  =p^{v_p(\delta)}.
\]
By the Chinese remainder theorem, the primary parts of $H$ can be chosen independently. Multiplying the averages gives
\[
  \frac{1}{|\mathcal H_b|}\sum_{H\in\mathcal H_b}s_H^2
  =\prod_{p\mid\delta}p^{v_p(\delta)}=\delta.
\]
Thus $\operatorname{mult}_{p_i}(\Delta_\varphi)=k_i$.
\end{proof}

If $p_i$ is of Type~$\mathrm{II}$, $\mathrm{III}$, or $\mathrm{IV}$ and $f^{-1}(p_i)\simeq C\times B$ ($|G_i|=1$), we give a lower bound for the total multiplicity of the intersection between the period curve and $\overline{\mathcal A}_{1,1}$ above $p_i$, divided by $n=\deg\pi$.

\begin{lemma}\label{lem:split-additive-product}
For each such $p_i$, we have
\[
  \operatorname{mult}_{p_i}\!\left(
    \frac{1}{n}\pi_*\varphi^*(2\overline{\mathcal A}_{1,1})
  \right)\ge\frac{\mu_i}{6}.
\]
\end{lemma}
\begin{proof}
On the local good-reduction cover of degree $r_0$, the special fiber is a product of elliptic curves with polarization degrees $a_i$ and $D/a_i$. Primitivity of $E$ gives $\gcd(a_i,D/a_i)=1$. The two polarization kernels therefore have coprime orders. The kernel $H$ extends over the good-reduction cover. Write the special fiber as $A_1\times A_2$ and choose a generator $(x_1,x_2)$ of $H$. Since $x_1$ and $x_2$ have coprime orders, $H=\langle x_1\rangle\times\langle x_2\rangle$. Thus the quotient is $(A_1/\langle x_1\rangle)\times(A_2/\langle x_2\rangle)$ with the product principal polarization.

The extended period map therefore meets $\overline{\mathcal A}_{1,1}$ at the special point, with multiplicity at least $1$. Since the cover has degree $r_0$ and $r_0\mu_i=12$, the normalized multiplicity of $2\overline{\mathcal{A}}_{1,1}$ at $p_{i}$ is at least $2/r_0=\mu_i/6$.
\end{proof}

\begin{proof}[Proof of Proposition~\ref{prop:upper}]
The genus-two Igusa cusp form $\chi_{10}$ is a section of $\lambda^{\otimes 10}$ with divisor
\[
  \operatorname{div}(\chi_{10})
  =\partial+2\overline{\mathcal A}_{1,1}
\]
on the toroidal compactification of $\mathcal A_2$
\cite[Section~6]{Clery}. By Lemma~\ref{lem:cyclic-principal-quotient}, $\varphi^*\chi_{10}$ is nonzero on each component of $\widetilde L$. The two local multiplicity estimates and~\eqref{eq:hodge-degree}
give
\[
  \sum_{\textup{Type }\mathrm I} k_i
  +\sum_{\substack{\textup{additive }p_{i}\\ |G_i|=1}}
       \frac{\mu_i}{6}
  \le \frac{10}{n}\deg\varphi^*\lambda
  =30-\sum_{\textup{additive }p_{i}}\frac{5\mu_i}{6}.
\]
For Type~$\mathrm I$, $r_i=1\le k_i$. For additive fibers, $r_i=2\le\mu_i$; when $|G_i|>1$, the type is $\mathrm{III}$ or $\mathrm{IV}$, so $2\le 5\mu_i/6$. Consequently,
\[
  \kappa=\sum_i r_i
  \le \sum_{\textup{Type }\mathrm I} k_i
     +\sum_{\substack{\textup{additive }i\\ |G_i|=1}}\mu_i
     +\sum_{\substack{\textup{additive }i\\ |G_i|>1}}
         \frac{5\mu_i}{6}
  \le 30. \qedhere
\]
\end{proof}

\section{The Integral Parabolic Lattice}\label{sec:parabolic}

\subsection{The rank and torsion-freeness of parabolic cohomology}

Choose $B'\subset\PP^2$ by removing finitely many points of $\Delta$ so that $\Delta\cap B'$ is smooth. Let $U = B' \setminus \Delta$ be the smooth locus, and write $j$ for the inclusion of the smooth locus on both $B'$ and the general line $L$. Let $V = R^1 f_{U*}\Z$ denote the local system dual to $\Lambda$. The restrictions of $f$ to $B'$ and to the general line $L$ are flat proper morphisms between smooth spaces with connected fibers. The fibers over general points of each component of the discriminant divisor are reduced, so neither morphism has strictly multiple fibers in codimension one. Dutta--Mattei--Shinder \cite[Corollary~2.14]{DMS} therefore give
\[
  R^1 f_*\Z \simeq j_*V \quad\text{on }B',
  \qquad
  R^1(f_L)_*\Z \simeq (j_L)_*(V|_{L\cap U})
  \quad\text{on }L,
\]
where $j_L:L\cap U\hookrightarrow L$. For each local monodromy $T_i$, write $L_i \subset \Lambda$ for the saturation of $(T_i - 1)\Lambda$. The stalk of $j_*V$ at $p_i$ is
\[
  (j_*V)_{p_i}
  =\{\alpha\in V_b:\alpha\circ T_i=\alpha\}
  =\{\alpha\in V_b:\alpha|_{L_i}=0\}.
\]

Define the parabolic cohomology group by
\[
  P=H^1\bigl(L,(j_L)_*(V|_{L^\circ})\bigr).
\]

\begin{lemma}\label{lem:parabolic-rank}
The sublattices $L_i$ span $\Lambda\otimes\Z_p$ over $\Z_p$ for every prime $p$. The group $P$ is torsion-free and has rank $\kappa-8$.
\end{lemma}
\begin{proof}
We first prove that $H^2(F,\Z)$ is free for every fiber over $B'$, then use integral invariant cycles and the Leray sequence to show that the saturations $L_i$ of $(T_i-I)\Lambda$ generate $\Lambda\otimes\Z_p$ over $\Z_p$ for every prime $p$. Finally, we compute $\rk P$ using Poincar\'e duality and the Euler characteristic of $j_*V_\Q$.

For the freeness of $H_1(F,\Z)$, note firstly that this holds for smooth fibers since they are tori. For a fiber of Type~$\mathrm I_k$, recall that it is obtained from $\PP^1$-bundles $P_1,\ldots,P_k$ over an elliptic curve $B$. For each $j$, the infinity section of $P_j$ is identified with the zero section of $P_{j+1}$ by a translation of $B$, where $P_{k+1}=P_1$. These translations induce the identity on $H_1(B,\Z)$. So the homology sequence for the cyclic arrangement of components gives
\[
  0\longrightarrow H_1(B,\Z)\longrightarrow H_1(F,\Z)
    \longrightarrow\Z\longrightarrow0.
\]
For an additive fiber, $F=(C\times B)/G\to B/G$ is
locally trivial with simply connected fiber $C$, so
$H_1(F,\Z)\simeq H_1(B/G,\Z)$. Thus $H_1(F,\Z)$ is free in each case, and the universal coefficient theorem gives that $H^2(F,\Z)$ is torsion-free.

Then we show that $L_i$ span $\Lambda\otimes\Z_p$ for every prime $p$. Let $\overline{\alpha}\in V/pV$ annihilate all $L_i$. Since $(T_i-I)\Lambda\subseteq L_i$, it is monodromy-invariant on $L^\circ$, hence on $U$ by $\pi_1(L^\circ)\twoheadrightarrow\pi_1(U)$~\cite{Chen}. Since $H^2(F_{p_i},\Z)$ is torsion-free, reduction modulo $p$ gives
\[
  H^1(F_{p_i},\F_p)
  \simeq \operatorname{Ann}_{V_b}(L_i)/p\operatorname{Ann}_{V_b}(L_i)
  \simeq \operatorname{Hom}(\Lambda_b/L_i,\F_p)
  \subseteq V_b/pV_b,
\]
where the second isomorphism uses that $\Lambda_b/L_i$ is free. Thus $\bar\alpha$ extends uniquely across $p_i$ since it vanishes on $L_i$ modulo $p$. Each irreducible component $D$ of $\Delta$ meets $L$, and the meridians around points of $D\cap B'$ are conjugate in $\pi_1(U)$. For $q$ on the same discriminant component as $p_i$, the local monodromy is $T_q=gT_i g^{-1}$, so $\operatorname{sat}((T_q-I)\Lambda)=gL_i$. Since $\bar\alpha$ is monodromy-invariant, it vanishes on $gL_i$ and hence extends across $q$. These extensions are unique and therefore glue to a section of $R^1f_*\F_p$ on $B'$.

Set $X'=f^{-1}(B')$. Recall that $\ell=f^*c_1(\mathcal O_{\PP^2}(1))$ is primitive by Lemma~\ref{lem:model}. Since $\PP^2\setminus B'$ and $X\setminus X'$ have complex codimension two, we have $H^1(X',\F_p)=H^1(X,\F_p)=0$, and restriction gives
\[
  H^2(\PP^2,\F_p)\simeq H^2(B',\F_p),\qquad
  H^2(X,\F_p)\simeq H^2(X',\F_p).
\]
Thus $H^2(B',\F_p)$ is generated by the restricted hyperplane class, whose pullback is $(\ell\bmod p)|_{X'}\ne0$. Hence $H^2(B',\F_p)\to H^2(X',\F_p)$ is injective. For $f'=f|_{X'}:X'\to B'$, the Leray five-term exact sequence gives
\[
  H^1(X',\F_p)\longrightarrow H^0(B',R^1f'_*\F_p)
  \xrightarrow{d_2} H^2(B',\F_p)
  \xrightarrow{(f')^*} H^2(X',\F_p).
\]
Since $H^1(X',\F_p)=0$, the map $d_2$ is injective. Its image is $\ker((f')^*)=0$, so $H^0(B',R^1f'_*\F_p)=0$. Hence $\bar\alpha=0$, so the $L_i$ span $\Lambda/p\Lambda$ and, by Nakayama's lemma, $\sum_i(L_i\otimes\Z_p)=\Lambda\otimes\Z_p$.

Since the $L_i$ span $\Lambda_{\Q}$, we have $H^0(L,j_*V_{\Q})=0$. The quotient $j_*V_{\Q}/j_!V_{\Q}$ is supported at finitely many points, so its cohomology in degrees $1$ and $2$ vanishes. The long exact sequence and Poincar\'e duality give
\[
  H^2(L,j_*V_{\Q})\simeq H_c^2(L^\circ,V_{\Q})
  \simeq H^0(L^\circ,V_{\Q}^{\vee})^\vee=0,
\]
where the last equality uses $V_{\Q}^{\vee}\simeq V_{\Q}$
by the polarization. With $N$ punctures, we obtain
\[
  \rk P=-\chi(L,j_*V_{\Q})
  =-\left(4(2-N)+\sum_{i=1}^N(4-r_i)\right)=\kappa-8.
\]
By the stalk computation above, a global section of $(j_*V)/p(j_*V)$ annihilates every $L_i\bmod p$. Since these span $\Lambda/p\Lambda$, we have $H^0(L,(j_*V)/p(j_*V))=0$. The exact sequence
\[
  H^0(L,(j_*V)/p(j_*V))\longrightarrow P
  \xrightarrow{\times p}P
\]
then gives $P[p]=0$ for every prime $p$. Thus $P$ is torsion-free.
\end{proof}

\subsection{The primitive embedding of $Q_\ell$ and its induced pairing}

Write $\ell^\perp=\{u\in H^2(X,\Z):q_0(u,\ell)=0\}$ for the orthogonal complement of $\ell$ with respect to the BBF form.

\begin{proposition}\label{prop:block}
The integral Leray filtration and restriction to $L$ induce a primitive embedding
\[
  \iota:Q_\ell=\ell^\perp/\Z\ell\hookrightarrow P.
\]
\end{proposition}
\begin{proof}
For a very general period in the locus preserving $\ell$ and the chosen ample class, the period line lies in no eigenspace of a nonscalar rational endomorphism of $T(X)_\Q$, so $\operatorname{End}_{\mathrm{HS}}(T(X)_\Q)=\Q$ and therefore, $T(X)_{\Q}$ is simple (cf.~\cite[proof of Theorem~6.2]{KLM}).

Let $\widetilde F_j$ be resolutions of the irreducible
components of $F$. The weight spectral sequence gives
\[
  \operatorname{Gr}_2^W H^2(F,\Q)
  \hookrightarrow \bigoplus_j H^2(\widetilde F_j,\Q).
\]
The symplectic form restricts to zero on each $\widetilde F_j$, so simplicity of $T(X)_{\Q}$ gives zero restriction to the right-hand side. Hence the image of $T(X)_{\Q}$ in $H^2(F,\Q)$ lies in $W_1$. By strictness,
\[
  \operatorname{im}\bigl(T(X)_{\Q}\to H^2(F,\Q)\bigr)
  \cap W_1H^2(F,\Q)
  =\operatorname{im}\bigl(W_1T(X)_{\Q}\to H^2(F,\Q)\bigr)
  =0.
\]
Since $\ell$ pulls back from the base, it also restricts to zero on $F$. The torsion-freeness of $H^2(F,\Z)$ then gives $\ell^\perp|_F=0$ integrally. Conversely, restriction to a smooth fiber already has kernel $\ell^\perp$.

Let $F^\bullet$ be the integral Leray filtration on
$H^2(f^{-1}(B'),\Z)\simeq H^2(X,\Z)$. The two edge maps give
\[
  F^1=\ker\!\left(H^2(X,\Z)\to H^0(B',R^2f_*\Z)\right)
      =\ell^\perp,\qquad
  F^2=f^*H^2(B',\Z)=\Z\ell.
\]
There are no incoming differentials to $E_2^{1,1}$, and its only possible outgoing differential is $d_2$. Hence
\[
  Q_\ell=F^1/F^2\simeq E_\infty^{1,1}
  =\ker\!\left(d_2:H^1(B',j_*V)\to H^3(B',\Z)\right).
\]
Since $H^3(\PP^2,\Z)=0$, the long exact sequence of the pair $(\PP^2,B')$ gives an injection
\[
  H^3(B',\Z)\hookrightarrow H^4(\PP^2,B';\Z)
  \simeq \bigoplus_{s\in\PP^2\setminus B'}\Z,
\]
where the isomorphism follows by excision around the deleted points. Thus $H^3(B',\Z)$ is torsion-free. Thus $H^1(B',j_*V)/Q_\ell\simeq\operatorname{im}(d_2)$ is torsion-free, so the inclusion of $Q_\ell$ is primitive.

Then, we show that the restriction map $H^1(B',j_*V)\to P$ has primitive image. Let $c\in P$ and suppose that $mc$ lies in the image for some nonzero integer $m$. Represent $c$ on $L^\circ$ by a cocycle $a$ with values in $V_b$. Write $\rho:\pi_1(L^\circ,b)\twoheadrightarrow\pi_1(U,b)$, so $K=\ker\rho$. Since $mc$ comes from $H^1(B',j_*V)$, its restriction to $L^\circ$ is represented both by $ma$ and by $a_U\circ\rho$ for some cocycle $a_U:\pi_1(U,b)\to V_b$. Their difference is a coboundary: there exists $v\in V_b$ such that
\[
  m\,a(g)-a_U(\rho(g))=gv-v
  \qquad\text{for all }g\in\pi_1(L^\circ,b).
\]
For $k\in K$, we have $\rho(k)=1$ and $kv=v$ because the action on $V_b$ factors through $\rho$. Hence 
\[
  m\,a(k)=a_U(1)+kv-v=0.
\]
Since $m\ne0$ and $V_b$ is torsion-free, $a(k)=0$ for every $k\in K$. The cocycle identity then gives
\[
  a(gk)=a(g)+g\,a(k)=a(g).
\]
So, $\widetilde a(\rho(g)):=a(g)$ defines a cocycle on $\pi_1(U,b)$.

Let $\beta=[\widetilde a]\in H^1(U,V)$. Since $a=\widetilde a\circ\rho$, we have $\beta|_{L^\circ}=c|_{L^\circ}$. As $c\in P$, its restriction to a punctured disk around each $p_i\in L\cap\Delta$ is zero, and so is that of $\beta$. Since $L$ meets every discriminant component, the vanishing at the points $p_i$ extends by parallel transport to all of $\Delta\cap B'$. By the Leray sequence for $j:U\hookrightarrow B'$, there is therefore a class $\widetilde c\in H^1(B',j_*V)$ with $\widetilde c|_U=\beta$. Now $\widetilde c|_L$ and $c$ agree on $L^\circ$, hence on $L$ by injectivity of $P\to H^1(L^\circ,V)$. Thus the image of $H^1(B',j_*V)\to P$ is primitive.

\end{proof}

For $\alpha,\beta\in V_b=H^1(F_b,\Z)$, set
\[
  B(\alpha,\beta)=\beta\bigl(DE^{-1}(\alpha)\bigr),
  \qquad DE^{-1}(\alpha)\in H_1(F_b,\Z).
\]
This monodromy-invariant form induces
$B:j_*V\otimes j_*V\to\Z_L$. For $a,b\in P=H^1(L,j_*V)$, put
\[
  \langle a,b\rangle_P=\int_L B_*(a\smile b).
\]
Write $q_\ell(\bar u,\bar v)=q_0(u,v)$ for the form on $Q_\ell$.

\begin{proposition}\label{prop:block-pairing}
There exists $\varepsilon\in\{1,-1\}$ such that
\[
  \langle\iota(\bar u),\iota(\bar v)\rangle_P
  =\varepsilon st\,q_\ell(\bar u,\bar v)
  \qquad\text{for all }\bar u,\bar v\in Q_\ell.
\]
\end{proposition}

\begin{proof}
Recall that $x|_F=mE$ on a smooth fiber, and set $\eta=x/m$. In a basis adapted to the polarization type $(1,D)$, the pairing
\[
  (\alpha,\beta)\longmapsto\int_F\alpha\wedge\beta\wedge E
\]
on $H^1(F,\Z)$ equals $DE^{-1}$ up to sign. 

By Bertini's theorem~\cite[Ch.~III, Cor.~10.9]{Hartshorne}, $X_L=f^{-1}(L)$ is smooth. Fiber integration against $\eta$ defines a pairing $R^1(f_L)_*\Q\otimes R^1(f_L)_*\Q\to\Q_L$ by
$(\alpha,\beta)\mapsto\int_{[F_b]}\alpha\smile\beta\smile\eta|_{F_b}$. On $L^\circ$, fiber integration against $\eta$ agrees up to sign with $(\alpha,\beta)\mapsto\beta(DE^{-1}\alpha)$. The equality extends over $L$ since both maps take values in the constant sheaf $\Q_L$.

For $u,v\in\ell^\perp$, multiplicativity of the Leray filtration and the Fujiki formula give
\[
  \langle\iota(\bar u),\iota(\bar v)\rangle_P
  =\varepsilon\int_{X_L}uv\eta
  =\varepsilon\int_X uv\ell\eta
  =\varepsilon c_X q_0(\ell,\eta)q_0(u,v).
\]
The other two Fujiki terms vanish because $q_0(\ell,u)=q_0(\ell,v)=0$. Finally, $c_Xq_0(\ell,\eta)=t^2d/m=st$.
\end{proof}

\section{The Determinant Bound and the Proof of the Main Theorem}\label{sec:classification}

For each puncture $p_i$ of $L$, take the following list:
\[
  \begin{cases}
    (Dk_i/\delta_i), & \text{Type }\mathrm{I}_{k_i},\\
    (D/a_i,\,(\mu_i-1)D/a_i), &
      \text{Types }\mathrm{II},\mathrm{III},\mathrm{IV}.
  \end{cases}
\]
These entries are positive integers since $\delta_i\mid D$ in Type $\mathrm{I}$ and $a_i\mid D$ in the additive types. The list at the $i$-th puncture has $r_i$ entries with sum $Dw_i$. Combining the lists gives $(y_j)_{j=1}^{\kappa}$, with
\[
  \kappa=\sum_i r_i,\qquad \sum_{j=1}^{\kappa}y_j=DW_D.
\]

\begin{proposition}\label{prop:determinant}
The determinant of the lattice $(P,\langle\, ,\,\rangle_P)$ satisfies
\begin{equation}\label{eq:detupper}
  |\det P|
  \le D^{-4}\prod_{j=1}^{\kappa}y_j
  \le D^{-4}\left(\frac{DW_D}{\kappa}\right)^{\kappa}.
\end{equation}
\end{proposition}
We first express $v_p(|\det P|)$ in terms of local monodromy, then compute the contribution of each singular fiber.

Fix a prime $p$. $V$ and $\Lambda$ denote $V\otimes_{\Z}\Z_p$ and $\Lambda\otimes_{\Z}\Z_p$, respectively. For a finite $\Z_p$-module $M$, write $\len M:=v_p(|M|)$. For a finitely generated $\Z_p$-module $M$, write $(M)_{\mathrm{tor}}$ for its torsion submodule. We also write $P$ for $P\otimes_{\Z}\Z_p$ and set $P_\Lambda=H^1(L,j_*\Lambda)$. Let $T_i$ be the monodromy around $p_i$ on $\Lambda$, and let $T_i^\vee$ act on $V=\Lambda^\vee$ by $T_i^\vee(\alpha)=\alpha\circ T_i^{-1}$. Set
\[
  f_i=\len\operatorname{coker}\!\left(
  V/\ker(T_i^\vee-I)\xrightarrow{\,DE^{-1}\,}
  \Lambda/\ker(T_i-I)\right).
\]
Put $b_i=\len((\Lambda/(T_i-I)\Lambda)_{\mathrm{tor}})$.

\begin{lemma}\label{lem:det-valuation}
Let $\tau=\len H_0(L^\circ,V)$. Then
\begin{equation}\label{eq:valuation}
  v_p(|\det P|)
  =\sum_i(f_i+b_i)-4v_p(D)-2\tau.
\end{equation}
\end{lemma}
\begin{proof}
The following argument for abelian surface fibrations is inspired by Cox and Zucker's computation of the discriminant for elliptic surfaces~\cite[Proposition~(1.27)]{CoxZucker}.

In a basis of $\Lambda$ adapted to the polarization $E$ of type $(1,D)$, the map $DE^{-1}:V\to\Lambda$ has Smith invariant factors $1,1,D,D$. Hence
\[
  \Lambda/DE^{-1}(V)\simeq(\Z_p/D\Z_p)^2.
\]

Write
\[
  \tau'=\len H_0(L^\circ,\Lambda),\qquad
  \tau_0=\len\bigl((P_\Lambda)_{\mathrm{tor}}\bigr).
\]
We will compute $v_p(|\det P|)$ for all $p$. To do this, we compute the lengths of the cokernels of the two inclusions
\[
  P\hookrightarrow P_\Lambda/\mathrm{tor}\hookrightarrow P^\vee.
\]

Now we compute length of cokernel of $P\hookrightarrow P_\Lambda/(P_\Lambda)_\mathrm{tor}$. Let $\mathcal C$ be the cokernel sheaf of $j_*V\xrightarrow{DE^{-1}}j_*\Lambda$. For $b\in L^\circ$, the stalk $\mathcal C_b$ has length $2v_p(D)$. The stalk $\mathcal{C}_{p_{i}}$ has length $2v_p(D)-f_i$. Thus, computing Euler characteristics using length, we get
\[
  \chi_p(L,\mathcal C)=4v_p(D)-\sum_i f_i.
\]

By Lemma~\ref{lem:parabolic-rank} $H^0(L,j_*\Lambda)=0$, the finite group $H^0(L,\mathcal C)$ injects into the torsion-free group $P$ and is therefore zero. The long exact sequence, together with $H^2(L,j_*S)\simeq H_0(L^\circ,S)$ for $S=V,\Lambda$, gives
\[
  \len(P_\Lambda/P)
  =-\chi_p(L,\mathcal C)-\tau+\tau'.
\]
The torsion subgroup of $P_\Lambda$ meets $P$ trivially. Hence the cokernel of $P\to P_\Lambda/(P_\Lambda)_{\mathrm{tor}}$ has length
\[
  -\chi_p(L,\mathcal C)-\tau+\tau'-\tau_0.
\]

Then we compute length of cokernel $P_\Lambda/(P_{\Lambda})_{\mathrm{tor}}\hookrightarrow P^\vee$. The natural map $H_c^1(L^\circ,V)\to P$ is surjective. By Poincar\'e--Lefschetz duality, its dual identifies $P^\vee=\operatorname{Hom}_{\Z_p}(P,\Z_p)$ with a saturated submodule of $H^1(L^\circ,\Lambda)/H^1(L^\circ,\Lambda)_{\mathrm{tor}}$. Over $\Q_p$, the images of compactly supported cohomology for $V$ and $\Lambda$ pair perfectly, $P^\vee$ is the saturation of the image of $P_\Lambda$ in $H^1(L^\circ,\Lambda)/H^1(L^\circ,\Lambda)_{\mathrm{tor}}$.

Set $R=\bigoplus_i\Lambda/(T_i-I)\Lambda$. The boundary sequence gives
\[
  0\to P_\Lambda\to H^1(L^\circ,\Lambda)
    \to R\to H_0(L^\circ,\Lambda)\to0.
\]
Since the $L_i$ span $\Lambda$ over $\Z_p$, the subgroup $R_{\mathrm{tor}}=\bigoplus_i L_i/(T_i-I)\Lambda$ surjects onto $H_0(L^\circ,\Lambda)$. Its intersection with the image of $H^1(L^\circ,\Lambda)$ therefore has length $\sum_i b_i-\tau'$. By universal coefficients theorem, the torsion of $H^1(L^\circ,\Lambda)$ has length $\tau$, and its kernel in $R$ has length $\tau_0$. Passing to the torsion-free quotient thus gives
\[
  \len\bigl(P^\vee/(P_\Lambda/(P_{\Lambda})_\mathrm{tor})\bigr)
  =\sum_i b_i-\tau'-(\tau-\tau_0).
\]
Adding the two cokernel lengths gives~\eqref{eq:valuation}.
\end{proof}

It remains to compute the summands in~\eqref{eq:valuation}.

\begin{lemma}\label{lem:det-local}
At each puncture $p_i$, we have
\[
 f_i+b_i=
 \begin{cases}
 v_p(Dk_i/\delta_i), & \text{in Type $\mathrm I_{k_i}$},\\
 v_p(D/a_i)+v_p((\mu_i-1)D/a_i), & \text{in Types $\mathrm{II}$, $\mathrm{III}$, and $\mathrm{IV}$}.
 \end{cases}
\]
\end{lemma}
\begin{proof}
At a puncture of Type $\mathrm{I}_{k_i}$, let $v$ be the primitive vanishing class, so $L_i=\Z_p v$. The maps 
\[
  V\longrightarrow\Z_p,\quad \alpha\longmapsto\alpha(v),
  \qquad
  \Lambda\longrightarrow\Z_p,\quad
  x\longmapsto E(v,x)/\delta_i
\]
are surjective and have kernels $V^{T_i^\vee}$ and $\Lambda^{T_i}$, respectively. Identifying $V/V^{T_i^\vee}$ with $\Z_p$ by $[\alpha]\mapsto\alpha(v)$ and $\Lambda/\Lambda^{T_i}$ with $\Z_p$ by $[x]\mapsto E(v,x)/\delta_i$, the map induced by $DE^{-1}$ is multiplication by $\pm D/\delta_i$, since
\[
  \frac{E(v,DE^{-1}\alpha)}{\delta_i}
  =\pm\frac{D}{\delta_i}\alpha(v).
\]
Since $(T_i-I)\Lambda=k_i\Z_p v$, we obtain
\[
f_i+b_i=v_p(D/\delta_i)+v_p(k_i)=v_p(Dk_i/\delta_i).
\]

Suppose the fiber over the puncture $p_i$ has Type $\mathrm{II}$, $\mathrm{III}$, or $\mathrm{IV}$.
Set $W=(T_i-I)\Lambda_{\Q_p}$ and $M=\Lambda\cap W$.
Since $T_i$ has finite order, $\Lambda_{\Q_p}=W\oplus\ker(T_i-I)$. Let $\pi_W:\Lambda_{\Q_p}\to W$ be the projection to the first factor, and put $M'=\pi_W(\Lambda)$. In the good-reduction model $(A\times B)/G$, the injectivity of $G\to B$ identifies $M$ with $H_1(A,\Z_p)$, and the injectivity of $G\to A$ gives $[M':M]=p^{v_p(|G|)}$.

Restriction to $M$ and projection onto $W$ give exact sequences
\[
  0\to V^{T_i^\vee}\to V
    \xrightarrow{\alpha\mapsto\alpha|_M} M^\vee\to0,
  \qquad
  0\to\Lambda^{T_i}\to\Lambda
    \xrightarrow{\pi_W} M'\to0,
\]
where $M^\vee=\operatorname{Hom}_{\Z_p}(M,\Z_p)$.
The restriction map is surjective since $\Lambda/M$ is free. Its kernel is $V^{T_i^\vee}$ because $M$ is the saturation of $(T_i-I)\Lambda$.

The polarization on $M$ is $a_i$ times a unimodular alternating form, and $W$ is orthogonal to the fixed subspace. Thus the map induced by $DE^{-1}$ sends $M^\vee$ onto $(D/a_i)M\subseteq M'$, giving
\[
  f_i=2v_p(D/a_i)+v_p(|G|).
\]
The torsion in $\Lambda/(T_i-I)\Lambda$ is $M/(T_i-I)M'$. Since $T_i-I$ is invertible on $W$,
\[
  [(T_i-I)M':(T_i-I)M]=[M':M].
\]
Together with $\det((T_i-I)|_W)=\mu_i-1$, this gives
\[
  b_i=v_p(\mu_i-1)-v_p(|G|),\qquad
  f_i+b_i=v_p(D/a_i)+v_p\bigl((\mu_i-1)D/a_i\bigr).
\]

\end{proof}

\begin{proof}[Proof of Proposition~\ref{prop:determinant}]
Since $\tau\ge0$, Lemmas~\ref{lem:det-valuation} and~\ref{lem:det-local} give
\[
  v_p(|\det P|)
  \le \sum_i(f_i+b_i)-4v_p(D)
  =\sum_{j=1}^{\kappa}v_p(y_j)-4v_p(D).
\]
This holds for every prime $p$. Therefore
\[
  |\det P|
  \le D^{-4}\prod_{j=1}^{\kappa}y_j
  \le D^{-4}
      \left(\frac{\sum_{j=1}^{\kappa}y_j}{\kappa}\right)^{\kappa}
  =D^{-4}\left(\frac{DW_D}{\kappa}\right)^{\kappa}.
\]
\end{proof}

Let $n_1\mid\cdots\mid n_{23}$ be the positive Smith invariant factors of $q_0$. Set $A=n_5$ and, for each prime $p$, set $\alpha_p=v_p(A)$.

\begin{lemma}\label{lem:smith}
\begin{enumerate}
\item[\textup{(i)}] There exists a primitive isotropic class $\ell$ such that $\divis_{q_0}(\ell)\mid A$.

\item[\textup{(ii)}] For every primitive isotropic class
$\ell$ and every prime $p$, at least $17$ Smith invariant factors of $q_\ell$ on $Q_\ell=\ell^\perp/\Z\ell$ are divisible by $p^{\alpha_p}$.
\end{enumerate}
\end{lemma}
\begin{proof}
\textup{(i)} Let $Q\subset\PP^{22}$ be the quadric of isotropic lines for $q_0$. Since $q_0$ is indefinite of rank $23$, Meyer's theorem~\cite[Ch.~IV, \S3.2, Corollary~2]{Serre} gives $Q(\Q)\ne\varnothing$.

For each prime $p\mid\det q_0$, put $N_p=H^2(X,\Z)\otimes\Z_p$. We seek a primitive vector $v_p\in N_p$ such that
\[
  q_0(v_p,v_p)=0,\qquad q_0(v_p,N_p)\not\subseteq p^{\alpha_p+1}\Z_p.
\]
Take an orthogonal decomposition $N_p=\bigoplus_a N_{p,a}$ in which the Gram matrix on $N_{p,a}$ is $p^aU_a$ with $U_a$ invertible over $\Z_p$. By the definition of $\alpha_p$,
\[
  \sum_{a\le\alpha_p}\rk N_{p,a}\ge5.
\]
By~\cite[Ch.~IV, Theorem~6(iv)]{Serre}, the restriction of $q_0$ to this sum has a nonzero isotropic vector over $\Q_p$. Scale it to a primitive vector $v_p\in\bigoplus_{a\le\alpha_p}N_{p,a}$. Its component in some $N_{p,a}$ is primitive. Since $U_a$ is invertible and the blocks are orthogonal, $q_0(v_p,N_{p,a})=p^a\Z_p$ with $a\le\alpha_p$, as required.

The condition $q_0(v_p,N_p)\not\subseteq p^{\alpha_p+1}\Z_p$ is open on $Q(\Q_p)$. By weak approximation on smooth quadrics with a rational point
\cite[p.~1353]{SwarbrickJones}, there is a rational isotropic line whose primitive integral
generator $\ell$ satisfies $v_p(\divis_{q_0}(\ell))\le\alpha_p$ at every $p\mid\det q_0$. For $p\nmid\det q_0$, unimodularity gives $v_p(\divis_{q_0}(\ell))=0$. Hence $\divis_{q_0}(\ell)\mid A$.

\textup{(ii)} Choose $x\in H^2(X,\Z)$ with $q_0(\ell,x)=d=\divis_{q_0}(\ell)$. Then $H^2(X,\Z)=\ell^\perp\oplus\Z x$. Choose lifts $e_1,\ldots,e_{21}\in\ell^\perp$ of a $\Z$-basis $\bar e_1,\ldots,\bar e_{21}$ of $Q_\ell$. In the basis $\ell,e_1,\ldots,e_{21},x$ of $H^2(X,\Z)$, deleting the rows and columns of the Gram matrix of $q_0$ corresponding to $\ell$ and $x$ gives the Gram matrix of $q_\ell$, since $q_0(e_i,e_j)=q_\ell(\bar e_i,\bar e_j)$.

If $\alpha_p=0$, every Smith factor is divisible by
$p^{\alpha_p}=1$. Otherwise, set $R=\Z_p/p^{\alpha_p}\Z_p$. Over $R$, the image of the Gram matrix of $q_0$ has at most four generators. The image of the Gram matrix of $q_\ell$ is a subquotient of this image, so it too has at most four generators
over the principal ideal ring $R$. Thus at least $21-4=17$ Smith factors of $q_\ell$ are divisible by $p^{\alpha_p}$.
\end{proof}

\begin{proof}[Proof of Theorem~\ref{thm:main}]
Choose a primitive isotropic class $\ell \in H^2(X,\Z)$ with $d = \divis_{q_0}(\ell) \mid A$ by Lemma~\ref{lem:smith}\textup{(i)}, and construct the fibration $f \colon X \to \PP^2$ of Lemma~\ref{lem:model} adapted to $\ell$. By Proposition~\ref{prop:upper}, Lemma~\ref{lem:parabolic-rank}, and Proposition~\ref{prop:block}, we have $21 \le \rk P = \kappa - 8 \le 22$, so $\kappa \in \{29, 30\}$.

By Propositions~\ref{prop:block} and~\ref{prop:block-pairing}, the primitive period block in $P$ is $(Q_\ell, \pm st\,q_\ell)$. If $\kappa = 29$, then $Q_\ell$ spans $P$ integrally and Lemma~\ref{lem:smith}\textup{(ii)} gives
\[
  |\det P| \ge (st)^{21} A^{17}.
\]
If $\kappa=30$, extend a $\Z_p$-basis of $Q_\ell\otimes\Z_p$ by one vector to a basis of $P\otimes\Z_p$. Apply to the full matrix the row and column operations that put $q_\ell$ in Smith normal form over $\Z_p$. Its $21\times21$ block then has diagonal entries $\pm st\,d_1,\ldots,\pm st\,d_{21}$, where the $d_j$ are the Smith factors of $q_\ell$.
Expanding along the last row, each nonzero term contains either all $21$ diagonal entries of the block or exactly $20$ of them. Each entry is divisible by $st$, and by Lemma~\ref{lem:smith}\textup{(ii)} at least $17$ are divisible by $st\,p^{\alpha_p}$. Each term therefore contains at least $16$ of these $17$ entries, so
\[
  v_p(|\det P|)\ge 20v_p(st)+16\alpha_p.
\]
Since $\alpha_p=v_p(A)$ for every prime $p$, this gives
$(st)^{20}A^{16}\mid |\det P|$. Hence
\[
  |\det P| \ge (st)^{20} A^{16}.
\]

Substituting $D = s^2$ and $D W_D = 30s$ from~\eqref{eq:weighted} into~\eqref{eq:detupper} gives
\[
  |\det P| \le s^{\kappa - 8} \left(\frac{30}{\kappa}\right)^{\kappa}.
\]
For $\kappa = 29$, comparing the two bounds gives $t^{21} A^{17} \le (30/29)^{29} < 3$. For $\kappa = 30$, comparing the two bounds gives $t^{20} A^{16} \le s^2 = (td/m)^2 \le t^2 A^2$. In either case, since $t, A \in \Z_{>0}$, we obtain $t = A = 1$, whence $c_X = t^2 = 1$ and $d = 1$. Choosing $x \in H^2(X,\Z)$ with $q_0(\ell,x) = 1$, the polarized Fujiki formula~\eqref{eq:polarized-fujiki} gives
\[
  \int_X \ell^4 = 0, \qquad \int_X \ell^2 x^2 = 2 c_X q_0(\ell,x)^2 = 2.
\]
By Debarre--Huybrechts--Macr\`i--Voisin~\cite[Theorem~1.5]{DHMV}, $X$ is deformation equivalent to $S^{[2]}$ for a K3 surface $S$.
\end{proof}

\renewcommand{\bibliofont}{\small}

\end{document}